\documentclass[11pt,a4paper]{memoir}

\usepackage[T1]{fontenc}
\usepackage[utf8]{inputenc}
\usepackage{lmodern}
\usepackage{microtype}
\usepackage{amsmath,amssymb,amsthm,mathtools,mathrsfs,bm}
\usepackage{enumitem}
\usepackage{xcolor}
\usepackage[colorlinks=true,linkcolor=blue!60!black,citecolor=blue!60!black,urlcolor=blue!60!black]{hyperref}

\usepackage{graphicx}
\usepackage{subcaption}

\setsecnumdepth{subsection}
\maxsecnumdepth{subsection}
\settocdepth{subsection}

\counterwithout{table}{section}

\setlrmarginsandblock{1in}{1in}{*}
\setulmarginsandblock{1in}{1in}{*}
\checkandfixthelayout

\numberwithin{equation}{section}

\theoremstyle{plain}
\newtheorem{theorem}{Theorem}[section]
\newtheorem{proposition}[theorem]{Proposition}
\newtheorem{corollary}[theorem]{Corollary}
\newtheorem{lemma}[theorem]{Lemma}

\theoremstyle{definition}

\theoremstyle{remark}

\newcommand{\R}{\mathbb{R}}

\newcommand{\cE}{{\mathcal E}}

\newcommand{\1}{\mathbf{1}}

\newcommand{\Sym}{\mathrm{Sym}}
\DeclareMathOperator{\myspan}{span}

\newcommand{\K}{\mathcal K}
\newcommand{\cC}{\mathcal C}
\newcommand{\tr}{\operatorname{Tr}}
\newcommand{\od}{\mathbin{\odot}}
\newcommand{\ip}[2]{\left\langle #1,#2\right\rangle}
\newcommand{\norm}[1]{\left\lVert #1\right\rVert}
\newcommand{\abs}[1]{\left\lvert #1\right\rvert}
\newcommand{\trans}{\mathsf T}

\usepackage{url}

\title{Associated ellipsoids from translation-invariant Minkowski tensors of rank two}
\author{
	Emil Dare\thanks{Corresponding author. Department of Mathematics, Aarhus University, Ny Munkegade 118, 8000 Aarhus C, Denmark. E-mail: \texttt{dare@math.au.dk}.}
}

\begin{document}
	\maketitle
	\begin{abstract}
		Which symmetric tensors of rank two occur as second moments of the $k$th
		area measure of a full-dimensional convex body in $n$-dimensional Euclidean space? For every dimension
		$n\geq 2$ and every $1\leq k\leq n-1$, we show that a tensor occurs
		precisely when it is positive definite and its largest eigenvalue is less
		than the sum of its eigenvalues divided by $n-k$. Each such tensor is
		realized by a unique centered ellipsoid that depends continuously on the
		tensor. Thus every full-dimensional convex body has an associated ellipsoid
		with the same rank-two Minkowski tensor of homogeneity $k$ and the same
		$k$th intrinsic volume.
		
		The proof is based on a differential formula describing how
		small linear perturbations of a convex body affect the total mass of the $k$th area measure. We then combine this formula with a convexity argument
		based on Kubota's formula and Pl\"ucker coordinates to establish
		the main result. We also show
		that for every even rank $s\geq 2$, a centered ellipsoid is uniquely determined by its rank $s$ tensor, whereas odd-rank tensors vanish on centered ellipsoids.

	\end{abstract}
	
	

	\newpage

	\section{Introduction}
	Translation-invariant Minkowski tensors are tensor-valued valuations
	on the family $\mathcal K^n$ of convex bodies (non-empty compact convex
	subsets of $\mathbb R^n$), where $n\geq2$ is the dimension of the Euclidean space. Formally, the
	translation-invariant Minkowski tensor $\Phi_k^{0,2}(K)$ of rank two
	and homogeneity $k$ is defined as a suitably normalized integral of
	the tensor product $u^2$ against the $k$th area measure of
	$K\in\mathcal K^n$, where $k\in\{0,\ldots,n-1\}$. Thus, these tensors
	contain information about the distribution of the outer unit normals
	of the underlying convex body.
	
	Translation-invariant Minkowski tensors form a subclass of the
	general Minkowski tensors, which play a central role in valuation
	theory through Alesker's characterization theorem \cite{Alesker1999}.
	For background in valuations, Minkowski tensors, and how translation-invariant Minkowski tensors describe anisotropy see \cite{HugSchneider2014,HugSchneiderSchuster2008,JensenKiderlen2017,McMullen1997,SchroederTurk2011,SchroederTurk2013,ZiegelNyengaardJensen2015}. Minkowski tensors generalize the scalar-valued intrinsic
	volumes by retaining directional information about the
	underlying convex body. However, this information generally
	does not determine the body uniquely. For full-dimensional convex bodies, determination up to
	translation by finitely many surface tensors is possible
	only for polytopes
	\cite{Kousholt2017,KousholtKiderlen2016}.
	Beyond reconstructing polytopes, one may seek a smooth
	representative that captures the geometric information
	contained in a given tensor. In this paper, we focus on ellipsoids as their principal directions and axis lengths are easily interpretable.
	In particular, we ask if every full-dimensional convex
	body has a unique centered ellipsoid with the same
	translation-invariant Minkowski tensor of rank two.
	This question has been answered in several special cases.
	
	In \cite{EriksenKiderlen2023DCG}, it was proven in $\mathbb R^2$
	that $\Phi_1^{0,2}$ is a homeomorphism onto its image when restricted
	to full-dimensional centered ellipses.
	In \cite{EriksenKiderlen2023AiG}, the same authors extended the
	homeomorphism result to $\Phi_{n-1}^{0,2}$ in $\mathbb R^n$,
	where they considered centered ellipsoids of revolution.
	Recently, in \cite{DareKiderlen2026}, these results were further
	extended. There, it was shown in $\mathbb R^n$ that the map
	$\Phi_k^{0,2}$, when restricted to centered full-dimensional
	ellipsoids, is a homeomorphism onto its image for $k=1$ and $k=n-1$.
	Our approach builds on \cite{EriksenKiderlen2023AiG,EriksenKiderlen2023DCG},
	and especially on \cite{DareKiderlen2026}. For details of the proofs in these special cases, see the papers cited above.

	In the present work, we extend these results to every $n\geq2$
	and every $k\in\{1,\ldots,n-1\}$. Although $\Phi_0^{0,2}$ is well
	defined, we exclude the case $k=0$, since the zeroth area measure
	is independent of $K$.
	To formulate the problem precisely, define the two sets
	\begin{align}
		\mathcal M_{k,2}
		&=
		\left\{
		\Phi_k^{0,2}(K):
		K\in\mathcal K^n,\ \operatorname{int}K\neq\varnothing
		\right\},
		\label{eq:general-rank-two-image-intro}\\
		\mathcal E_{k,2}
		&=
		\left\{
		\Phi_k^{0,2}(AB^n):
		A\in\Sym_+(n)
		\right\},
		\label{eq:ellipsoid-rank-two-image-intro}
	\end{align}
	where $B^n$ is the Euclidean unit ball and $\Sym_+(n)$ is the
	cone of real symmetric positive definite $n\times n$ matrices.
	The first main contribution of this paper is that these two sets
	coincide, and we give a precise description of their common image
	in Theorem~\ref{thm:rank-two-image}.
	
	Theorem~\ref{thm:rank-two-main} further shows that the restriction of $\Phi_k^{0,2}$ to centered full-dimensional ellipsoids is a homeomorphism onto this image.

	A consequence is that every full-dimensional convex body $K$
	has a unique centered ellipsoid $A_k(K)B^n$ satisfying
	\begin{equation*}
		\Phi_k^{0,2}(K)
		=
		\Phi_k^{0,2}(A_k(K)B^n).
	\end{equation*}
	The rank-two translation-invariant Minkowski tensor therefore
	determines a canonical associated ellipsoid for each $k$.
	This allows for summary statistics as in
	\cite{EriksenKiderlen2023DCG,DareKiderlen2026}
	to be considered for all $k\in\{1,\ldots,n-1\}$.

	The last part of the paper considers translation-invariant Minkowski tensors of rank $s>2$. We show that odd-rank tensors vanish on centered ellipsoids, while tensors of even rank still determine the ellipsoid uniquely through repeated contraction to rank two. In contrast to the rank-two case, however, their ellipsoid images are not full-dimensional in the corresponding tensor spaces.

	The paper is organized as follows.
	Section~\ref{sec:preliminaries} introduces the notation,
	states the main results, and proves the inclusion
	$\mathcal M_{k,2}\subseteq\mathcal C_{n,k}$.
	Section~\ref{sec:ellipsoid-map} proves
	Theorem~\ref{thm:rank-two-main}.
	Section~\ref{sec:higher-rank} discusses higher-rank tensors
	and their relation to moment and reconstruction problems.

	\section{Preliminaries and initial results}\label{sec:preliminaries}
	We first introduce the notation and recall the basic facts used throughout the paper.
	Minkowski tensors take values in finite-dimensional spaces of symmetric
	tensors. For $s\geq0$, we let $\mathbb{T}^s(\R^n)$ denote the space of symmetric tensors of
	rank $s$ on $\R^n$. We regard $T\in\mathbb{T}^s(\R^n)$ as a symmetric
	$s$-linear map
	\begin{equation*}
		T:(\R^n)^s\longrightarrow\R,
	\end{equation*}
	and write
	\begin{equation*}
		v^{ s}
		=
		v\od\cdots\od v
	\end{equation*}
	for the symmetric tensor power of $v\in\R^n$. More generally, if $v_1,\ldots, v_s \in \mathbb{R}^n$, we define $v_1\od\cdots\od v_s$ as in \cite[p.~29]{HugSchneider2017}. 
	If $e_1,\ldots,e_n$ is the standard
	orthonormal basis of $\R^n$ then $\mathbb{T}^s(\R^n)$ is spanned by
	the tensors
	\begin{equation*}
		e_1^{ \alpha_1}\od\cdots\od e_n^{ \alpha_n},
		\qquad
		\alpha_i\in\mathbb N_0, \ \alpha_1+\cdots+\alpha_n=s,
	\end{equation*}
	and these tensors form a basis. Thus, the space $\mathbb{T}^s(\R^n)$ is finite-dimensional with
	\begin{equation}\label{eq:dimtrace}
		\dim\mathbb{T}^s(\R^n)
		=
		\binom{n+s-1}{s}  ,
	\end{equation} see \cite[Prop.~7.3.8]{BocciChiantini2019}.
	
	The Euclidean inner product $\ip{\cdot}{\cdot}$ identifies each $T\in\mathbb{T}^2(\R^n)$ with the unique self-adjoint linear map
	$T^\sharp : \mathbb{R}^n \rightarrow \mathbb{R}^n$ satisfying
	\begin{equation*}
		\ip{T^\sharp x}{y}
		=
		T(x,y),
		\qquad x,y\in\R^n,
	\end{equation*}
	see \cite[Chaps.~11--13]{LiesenMehrmann2025}.
	We call $T$ positive definite if $	T(x,x)>0$ for every $x\in\R^n\setminus\{0\}$, or equivalently if all the eigenvalues of $T^\sharp$ are strictly positive. 
	In the following, we will freely speak of eigenvalues of $T$, understood as the corresponding eigenvalues of $T^\sharp$. Thus, we let  $\lambda_1(T),\ldots,\lambda_n(T)$ denote the eigenvalues of $T^\sharp$, counted
	with multiplicity.

	We let $\operatorname{Sym}(n)$ denote the space of symmetric $n\times n$
	matrices and $\operatorname{Sym}_{+}(n)$ the cone of positive definite
	symmetric matrices.

	By the duality between symmetric rank two tensors and matrices, we define the tensor space and the positive-definite cone $\mathbb{T}^2(\R^n)$ and $\mathbb{T}^2_+(\R^n)$ by the identifications 
	\begin{align*}
		T\in\mathbb{T}^2(\R^n)
		&\Longleftrightarrow
		T^\sharp\in\operatorname{Sym}(n),\\
		T\in\mathbb{T}_+^2(\R^n)
		&\Longleftrightarrow
		T^\sharp\in\operatorname{Sym}_{+}(n).
	\end{align*}

	For $1\leq k\leq n-1$, define
	\begin{equation}\label{eq:Cnk-def}
		\cC_{n,k}
		=
		\left\{
		T \in 	\mathbb{T}_+^2(\R^n) \ : \
		\lambda_i(T)<\frac{\lambda_1(T)+\cdots +\lambda_n(T)}{n-k},
		\quad i=1,\ldots,n
		\right\}.
	\end{equation}
	For $1\leq k\leq n-2$, $\cC_{n,k}$ is a proper subcone of
	$\mathbb{T}_+^2(\R^n)$, whereas
	$\mathcal C_{n,n-1}=\mathbb T_+^2(\R^n)$.
	The set $\cC_{n,k}$ will be used to describe the two sets $ \mathcal M_{k,2}$ and $\mathcal E_{k,2}$.

	We next introduce area measures and translation-invariant Minkowski tensors. Here, and throughout the rest of the paper, we will assume that $k \in \{1, \ldots, n-1\}$. Again, we let $\K^n$ be the family of non-empty compact convex subsets of $\R^n$,
	equipped with the Hausdorff metric. 
	We write $B^n$ for the Euclidean unit ball
	and $S^{n-1}$ for the unit sphere in $\mathbb{R}^n$. 
	We use the conventions and notations from \cite[Chap.~4]{Schneider2014} and let $S_k(K,\cdot)$ denote the $k$th area
	measure of $K$. We write the total mass of the $k$th area measure as
	\begin{equation}\label{eq:sk-mixed-volume}
		s_k(K)
		=
		S_k(K,S^{n-1})
		=
		nV(K[k],B^n[n-k])=\frac{n\kappa_{n-k}}{\binom{n}{k}}V_k(K),
	\end{equation}
	where $V(K[k],B^n[n-k])$ denotes the mixed volume with $K$ occurring $k$
	times and $B^n$ occurring $n-k$ times, and $V_k(K)$ is the intrinsic volume of homogeneity  $k$ of $K$, see
	\cite[Sec.~4.2 and 5.1]{Schneider2014}. 
	We define the unnormalized translation-invariant Minkowski tensor of rank $s$ by
	\begin{equation}\label{eq:Mks-def}
		M_{k,s}(K)
		=
		\int_{S^{n-1}}u^{ s}\,S_k(K,du).
	\end{equation}
	For $s=2$, we simply write $M_k=M_{k,2}$. These unnormalized tensors are related to $\Phi_k^{0,s}(K)$ by
	\begin{equation}\label{eq:Phi-M-relation}
		\Phi_k^{0,s}(K)
		=
		\frac{\binom{n}{k}}{n\kappa_{n-k}}
		\frac{1}{s!}\frac{\omega_{n-k}}{\omega_{n-k+s}}
		M_{k,s}(K),
	\end{equation}
	where $\kappa_j=\pi^{j/2}/\Gamma(1+j/2)$, $\omega_j=j\kappa_j$, and
	$\Phi_k^{0,s}(K)$ denotes the translation-invariant Minkowski tensor of rank
	$s$ using the normalization given in \cite{Schneider2014}.
	For $t>0$, $x\in\R^n$, and $U\in O(n)$, these Minkowski tensors satisfy
	\begin{align}
		\Phi_k^{0,s}(tK+x)
		=
		t^k\Phi_k^{0,s}(K),\qquad  \Phi_k^{0,s}(UK)
		&=
		\rho_s(U)\bigl(\Phi_k^{0,s}(K)\bigr),
		\label{eq:Phi-rotation}
	\end{align}
	where $\rho_s(U):\mathbb{T}^s(\mathbb R^n) \to\mathbb{T}^s(\mathbb R^n) $ is defined on decomposable
	symmetric tensors by
	\begin{equation*}
		\rho_s(U)(v_1\od\cdots\od v_s)
		=
		Uv_1\od\cdots\od Uv_s
	\end{equation*}
	and extended linearly.
	We are now in a position to formulate the main results of this paper regarding the sets
	$\mathcal M_{k,2}$ and $\mathcal E_{k,2}$. The first result shows these two sets coincide and gives their exact description.
	
	\begin{theorem}\label{thm:rank-two-image}
		For $1\leq k\leq n-1$,
		\begin{equation*}
			\mathcal M_{k,2}
			=
			\mathcal E_{k,2}
			=
			\cC_{n,k}.
		\end{equation*}
	\end{theorem}
	Clearly, $ \mathcal E_{k,2}
	\subseteq
	\mathcal M_{k,2},
	$ since every centered full-dimensional ellipsoid is a full-dimensional convex body. The
	non-trivial parts are therefore to show that $\mathcal{M}_{k,2} \subseteq \cC_{n,k}$ and that every tensor in
	$\cC_{n,k}$ is attained by a centered ellipsoid. The first statement is proved
	in Proposition~\ref{prop:general-body-cone}, while the second claim follows from
	the next theorem, proved in Section~\ref{sec:ellipsoid-map}. 
	
	\begin{theorem}\label{thm:rank-two-main}
		The map
		\begin{equation*}
			F_{k,2}:\Sym_{+}(n)\longrightarrow\mathbb{T}_{+}^2(\R^n),
			\qquad
			F_{k,2}(A)=\Phi_k^{0,2}(A B^n),
		\end{equation*}
		is a homeomorphism from $\Sym_{+}(n)$ onto $\cC_{n,k}$.
	\end{theorem}
	We remark that this theorem offers a stronger statement than needed to prove Theorem \ref{thm:rank-two-image}. It shows that every
	tensor in $\cC_{n,k}$ determines a unique centered ellipsoid and that this
	ellipsoid depends continuously on the tensor.

	The two theorems above give the following corollary. Its final assertion follows by taking traces and using \eqref{eq:sk-mixed-volume} and \eqref{eq:Phi-M-relation}.

	\begin{corollary}\label{cor:associated-ellipsoid}
		Let $K\in\K^n$ be full-dimensional and let $1\leq k\leq n-1$.
		Then there exists a unique $A_k(K)\in\Sym_{+}(n)$ such that
		\begin{equation*}\label{eq:associated-ellipsoid}
			\Phi_k^{0,2}(K)
			=
			\Phi_k^{0,2}\bigl(A_k(K)B^n\bigr).
		\end{equation*}
		In particular,
		\begin{equation*}
			A_k(K)
			=
			F_{k,2}^{-1}\bigl(\Phi_k^{0,2}(K)\bigr).
		\end{equation*}
		Moreover,
		\begin{equation*}
			V_k(A_k(K)B^n)=V_k(K).
		\end{equation*}
	\end{corollary}
	This corollary answers the question posed in the introduction. For every translation-invariant Minkowski tensor of rank two arising
	from a full-dimensional convex body it associates a unique centered ellipsoid. This ellipsoid provides a summary of the directional information through familiar geometric characteristics such as principal directions and axis ratios. For examples with $k \in \{1,n-1\}$, see \cite{DareKiderlen2026}.

	We end this section by proving the inclusion
	\begin{equation*}
		\mathcal M_{k,2}
		\subseteq
		\cC_{n,k}.
	\end{equation*}
	
	The reverse inclusion, and hence the completion of the proof of
	Theorem~\ref{thm:rank-two-image}, will follow at the end of the next section
	from Theorem~\ref{thm:rank-two-main}.

	To prove this inclusion, we show that $\Phi_{k}^{0,2}(K)$ satisfies the eigenvalue inequalities in $\cC_{n,k}$ for any $K \in \mathcal{K}^n$ with non-empty interior. 
	Our argument considers a linear
	deformation of $K$ in a fixed direction. To this end, we need to understand how
	the total mass $s_k(K)$ of the $k$th area measure changes under small linear transformations of $K$. Being precise, we need to consider the derivative of $s_k(A_t K)$ at $t=0$ for a differentiable
	family of linear transformations $A_t$.  The following lemma expresses this in terms of $M_k(K)$.

	\begin{lemma}\label{lem:linear-first-variation}
		Let $K\in\mathcal K^n$, $H\in\Sym(n)$, and let
		$t\mapsto A_t$ be differentiable at $t=0$ with
		\begin{equation*}
			A_0=I,
			\qquad
			A'_0=H.
		\end{equation*}
		Then
		\begin{equation}\label{eq:linear-first-variation}
			\left.\frac{d}{dt}\right|_{t=0}s_k(A_tK)
			=
			(\tr H)s_k(K)
			-
			(n-k)\,\tr\!\bigl(HM_k(K)^\sharp\bigr).
		\end{equation}
	\end{lemma}
	\begin{proof}
		Since $A_0=I$, continuity of the determinant gives $\det(A_t)>0$ for all
		sufficiently small $t$. As we are interested in the derivative at $0$, we may without loss assume $t$ is such that $\det(A_t)>0$. Thus $A_t$ is invertible, and we put
		$L_t=A_t^{-1}B^n$. By \eqref{eq:sk-mixed-volume}, \cite[p.~282]{Schneider2014}, and \cite[Thm.~5.1.7]{Schneider2014},
		\begin{equation*}
			\frac1n s_k(A_tK)
			=
			V(A_tK[k],B^n[n-k])
			=
			\det(A_t)V(K[k],L_t[n-k]).
		\end{equation*}
		Since $L_0=B^n$, differentiation gives
		\begin{align}
			\left.\frac{d}{dt}\right|_{t=0} \frac1n s_k(A_tK)
			&=
			\frac{s_k(K)}n
			\left.\frac{d}{dt}\right|_{t=0}\det(A_t)
			+
			\left.\frac{d}{dt}\right|_{t=0}
			V(K[k],L_t[n-k]).
			\label{eq:Lemma_Two_terms}
		\end{align}
		The first term in \eqref{eq:Lemma_Two_terms} can be simplified directly using Jacobi's formula:
		\begin{equation*}
			\left.\frac{d}{dt}\right|_{t=0}\det(A_t)
			=
			\tr H.
		\end{equation*}
		We now turn to the second term. Before doing so, it is convenient to establish the
		uniform convergence
		\begin{equation}\label{eq:supdef}
			\sup_{u\in S^{n-1}}
			\left|
			\frac{h_{L_t}(u)-1}{t}
			+
			\ip{Hu}{u}
			\right|
			\longrightarrow 0,
			\qquad t\to0.
		\end{equation}
		The support function of $L_t$ is given by
		\begin{equation*}
			h_{L_t}(u)
			=
			h_{B^n}(A_t^{-\trans}u)
			=
			\|A_t^{-\trans}u\|.
		\end{equation*}
		Differentiating $A_tA_t^{-1}=I$ at $t=0$ and using that $H$ is symmetric gives
		\begin{equation*}
			\frac{A_t^{-1}-I}{t}
			\longrightarrow -H,
			\qquad
			\frac{A_t^{-\trans}-I}{t}
			\longrightarrow -H, \quad t \rightarrow 0,
		\end{equation*}
		in the operator norm.
		Hence
		\begin{align*}
			\frac{A_t^{-1}A_t^{-\trans}-I}{t}
			&=
			A_t^{-1}\frac{A_t^{-\trans}-I}{t}
			+
			\frac{A_t^{-1}-I}{t}\longrightarrow -2H, \quad t \rightarrow 0.
		\end{align*}
		For $u\in S^{n-1}$, it follows that
		\begin{align*}
			\frac{\|A_t^{-\trans}u\|^2-1}{t}
			&=
			\ip{
				\frac{A_t^{-1}A_t^{-\trans}-I}{t}u
			}{u}\longrightarrow
			-2\ip{Hu}{u},  \quad t \rightarrow 0,
		\end{align*}
		uniformly in $u\in S^{n-1}$. Moreover,
		\begin{equation*}
			\sup_{u\in S^{n-1}}
			\left|
			\|A_t^{-\trans}u\|-1
			\right|
			\leq
			\|A_t^{-\trans}-I\|_{\mathrm{op}}
			\longrightarrow0, \quad t \rightarrow 0,
		\end{equation*}
		so $\|A_t^{-\trans}u\|\to1$ uniformly in $u\in S^{n-1}$.
		
		Therefore,
		\begin{align*}
			\frac{h_{L_t}(u)-1}{t}
			&=
			\frac{\|A_t^{-\trans}u\|-1}{t}
			=
			\frac{\|A_t^{-\trans}u\|^2-1}
			{t\bigl(\|A_t^{-\trans}u\|+1\bigr)}
			\longrightarrow
			-\ip{Hu}{u}, \quad t \rightarrow 0,
		\end{align*}
		uniformly in $u\in S^{n-1}$, which proves \eqref{eq:supdef}.
		Having proved \eqref{eq:supdef}, we return to the second term in \eqref{eq:Lemma_Two_terms}. 
		This derivative is the limit of
		\begin{equation*}
			\frac{
				V(K[k],L_t[n-k])-V(K[k],B^n[n-k])
			}{t}
		\end{equation*}
		as $t \rightarrow 0$. Now write the numerator of the above expression as the  telescoping sum
		\begin{align*}
			&V(K[k],L_t[n-k])-V(K[k],B^n[n-k])\\
			&\qquad=
			\sum_{j=1}^{n-k}
			\Big(
			V(K[k],L_t[j],B^n[n-k-j])
			-
			V(K[k],L_t[j-1],B^n[n-k-j+1])
			\Big).
		\end{align*}
		By the integral representation of mixed volumes,
		\cite[Thm.~5.1.7]{Schneider2014}, the $j$th summand equals
		\begin{equation*}
			\frac1n
			\int_{S^{n-1}}
			\bigl(h_{L_t}(u)-1\bigr)\,
			S\bigl(K[k],L_t[j-1],B^n[n-k-j],du\bigr).
		\end{equation*}
		Consequently,
		\begin{align}
			&\frac{
				V(K[k],L_t[n-k])-V(K[k],B^n[n-k])
			}{t}
			\notag\\
			&\qquad=
			\frac1n\sum_{j=1}^{n-k}
			\int_{S^{n-1}}
			\frac{h_{L_t}(u)-1}{t}\,
			S\bigl(K[k],L_t[j-1],B^n[n-k-j],du\bigr).
			\label{eq:mixed-volume-difference-quotient}
		\end{align}
		It remains to determine the limit as $t \rightarrow 0$.  As the mixed area measures are weakly continuous (\cite[Thm.~4.2.1 and (5.21)]{Schneider2014}), we have
		\begin{equation*}
			S\bigl(K[k],L_t[j-1],B^n[n-k-j],\cdot\bigr)
			\rightarrow
			S\bigl(K[k],B^n[n-k-1],\cdot\bigr)
			=
			S_k(K,\cdot), \quad t \rightarrow 0.
		\end{equation*}
		Thus, we obtain, for every $j=1,\ldots,n-k$,
		\begin{align*}
			&\int_{S^{n-1}}
			\frac{h_{L_t}(u)-1}{t}\,
			S\bigl(K[k],L_t[j-1],B^n[n-k-j],du\bigr)\longrightarrow
			-\int_{S^{n-1}}
			\ip{Hu}{u} \,S_k(K,du), \quad t \rightarrow 0.
		\end{align*}
		Here we use the uniform convergence in \eqref{eq:supdef}, together with weak convergence of the measures.  By \eqref{eq:mixed-volume-difference-quotient}, we get 
		\begin{equation}\label{eq:final1}
			\left.\frac{d}{dt}\right|_{t=0}
			V(K[k],L_t[n-k])
			=
			-\frac{n-k}{n}
			\int_{S^{n-1}}
			\ip{Hu}{u}\,S_k(K,du)=
			-\frac{n-k}{n}\,
			\tr\!\bigl(HM_k(K)^\sharp\bigr),
		\end{equation}
		where the last equality follows from
		\begin{equation*}
			M_k(K)^\sharp
			=
			\int_{S^{n-1}}uu^{\trans}\,S_k(K,du)
		\end{equation*}
		and
		$\tr(Huu^{\trans})=\ip{Hu}{u}$. Substituting \eqref{eq:final1} into \eqref{eq:Lemma_Two_terms} completes the proof.

	\end{proof}
	We first apply Lemma~\ref{lem:linear-first-variation} to determine the image of $\Phi_{k}^{0,2}$ for full-dimensional convex bodies $K$. 
	The requirement of only considering full dimensional convex bodies has the immediate consequence that $M_k(K)^\sharp \in \Sym_{+}(n)$, which for instance follows by noting that the area measure $S_k(K,\cdot)$ is not concentrated on any great subsphere $v^\perp\cap S^{n-1}$ for $v \in S^{n-1}$. 
	We remark that the following proposition is a direct generalization of \cite[Prop.~4.2]{DareKiderlen2026}.  
	
	\begin{proposition}
		\label{prop:general-body-cone}
		If $K\in\K^n$ is full-dimensional, then
		\begin{equation*}
			\Phi_k^{0,2}(K)\in\cC_{n,k}.
		\end{equation*}
	\end{proposition}
	
	\begin{proof}
		Since $\Phi_k^{0,2}$ is a positive multiple of $M_k$ and
		$\cC_{n,k}$ is invariant under multiplication by positive constants, it is
		enough to work with $M_k$. Moreover, since $K$ has non-empty interior,
		$M_k(K)^\sharp$ is positive definite. It therefore remains to prove
		\begin{equation}\label{eq:general-directional-cone}
			(n-k)\int_{S^{n-1}}\ip{u}{v}^2\,S_k(K,du)
			<
			s_k(K),
			\qquad
			v\in S^{n-1}.
		\end{equation}
		Fix $v\in S^{n-1}$ and let
		\begin{equation*}
			P_v=vv^{\trans}=(v^{2})^\sharp
		\end{equation*}
		denote the orthogonal projection onto $\myspan{v}$ and define
		\begin{equation*}
			A_\lambda
			=
			I+(\lambda-1)P_v
			=
			P_{v^\perp}+\lambda P_v,
			\qquad \lambda\in\R.
		\end{equation*}
		Let $K_\lambda= A_\lambda K$ and define the function $F_v(\lambda)=s_k(K_\lambda )$ for $\lambda \in \mathbb{R}$. Since
		\begin{align*}
			\tr\!\bigl(P_vM_k(K)^\sharp\bigr)
			&=
			\int_{S^{n-1}}\tr(P_vuu^{\trans})\,S_k(K,du)\\
			&=
			\int_{S^{n-1}}\ip{u}{v}^2\,S_k(K,du),
		\end{align*} Lemma~\ref{lem:linear-first-variation}, applied with $t = \lambda-1$, and $H=P_v$, gives
		\begin{equation*}
			F_v'(1)
			=
			s_k(K)
			-
			(n-k)\int_{S^{n-1}}\ip{u}{v}^2\,S_k(K,du).
		\end{equation*}
		Thus, the proof is complete if we can show that $F_v'(1)>0$. This will be shown using convexity.

		Since $s_k$ is a positive multiple of the $k$th intrinsic volume, Kubota's
		formula gives
		\begin{equation}\label{eq:Kubotas}
			F_v(\lambda)
			=
			b_{n,k}\int_{G(n,k)}f_L(\lambda)\,\nu_k(dL),
			\qquad
			f_L(\lambda)=V_k(P_LK_\lambda),
		\end{equation}
		for some $b_{n,k}>0$, see \cite[eq.~(5.72)]{Schneider2014}. Here $G(n,k)$ is the Grassmannian of $k$-dimensional linear subspaces of
		$\R^n$, equipped with its invariant (under rotations) probability measure $\nu_k$, and
		$P_L:\R^n\to L$ denotes the orthogonal projection onto $L\in G(n,k)$.

		We start by considering the integrand in \eqref{eq:Kubotas} for a fixed $L \in G(n,k)$. We aim to show that $\lambda \mapsto f_L(\lambda)$ is convex in $\lambda$ using \cite{Shephard1964} and the notion of \emph{shadow systems}.

		Let $L \in G(n,k)$ be fixed. As the set $\{L \in G(n,k) \ : \ v \in L\}$ is a $\nu_k$-null set, we may assume without loss that $P_{L^\perp} v\neq 0$ and we can define $a= P_{L^\perp}v / \| P_{L^\perp} v \|$.
		\\
		Now consider the set $\hat{K}_L = \{ P_L P_{v^\perp }x+\langle x,v \rangle a \ : \ x \in K\}$. Following \cite{Shephard1964}, we define the \emph{shadow system} 
		\begin{align*}
			\widehat K(u)
			&=\{y\in L:\text{ there exists }\gamma\in\mathbb R
			\text{ such that }y+\gamma(u+a)\in\widehat K_L\}\\
			&=\{P_Lz-\langle z,a\rangle u:z\in\widehat K_L\}\\
			&=\{P_LP_{v^\perp}x-\langle x,v\rangle u:x\in K\}
		\end{align*}
		for $u \in L$.
		The family of sets $(\hat K(u))_{u \in L}$ corresponds to the shadows of $\hat{K}_L$ onto $L$ in the direction $u+a$ for $u \in L$. 
		
		Letting $u_\lambda = -\lambda P_L v$ for $\lambda \in \mathbb{R}$, we obtain
		\begin{equation*}
			\hat{K}(u_\lambda)
			= \{P_L P_{v^\perp} x+ \lambda P_L P_v x \ : \ x \in K \}= P_L K_\lambda.
		\end{equation*}
		Convexity of $f_L(\lambda)$ now follows if we can show that the map $u \mapsto V_k(\hat{K}(u))$ is convex in $u\in L$. 
		This follows from \cite{Shephard1964}. Indeed, $\hat{K}_L$ is contained in the $k+1$ dimensional space $L+ \myspan{a}$, and after identifying $L+ \myspan{a}$ with $\mathbb{R}^{k+1}$ and $L$ with a hyperplane in this space, we can directly apply \cite[p.~231]{Shephard1964}.
		
		As the integrand in \eqref{eq:Kubotas} is convex, it follows directly that $F_v(\lambda)$ is convex. Furthermore, since $K_{-\lambda}=R_vK_\lambda$
		for any reflection $R_v$ in $v^\perp$, the invariance under reflections of $\nu_k$ gives that $F_v$ is even. 
		
		We conclude that $F_v(0)\leq F_v(1)$. We will now argue that this inequality is
		strict. For $L\in G(n,k)$, convexity of $f_L$ yields
		\begin{equation*}
			f_L(0)
			\leq
			\frac{1}{2}\bigl(f_L(-1)+f_L(1)\bigr),
		\end{equation*}
		where we extend to all $L \in G(n,k)$ using continuity. 
		
		Choose $L_0\in G(n,k)$ such that $v\in L_0$. Then $0=f_{L_0}(0) < f_{L_0}(j)$ for $j \in \{-1,1\}$. By continuity and the above display equation, we conclude that
		\begin{equation*}
			f_M(0)
			<	 	\frac{1}{2}\bigl(f_M(-1)+f_M(1)\bigr),
		\end{equation*}
		for  all $M\in G(n,k)$ in a small neighborhood around $L_0$. This implies $F_v(0)< F_v(1)$. 
		To show $F_v'(1)>0$, we recall that convexity of $F_v$ implies $F_v(t) \geq F_v(1)+F'_v(1)(t-1)$ for $t \in \mathbb{R}$. Hence, with $t=0$, we get
		\begin{equation*}
			F_v'(1)\geq  \frac{F_v(1)-F_v(0)}{1-0}>0,
		\end{equation*}
		which concludes the proof.

	\end{proof}
	With the proof of Proposition \ref{prop:general-body-cone} completed this marks the end of this section, and in the following section we focus our attention on ellipsoids.
	\newpage
	\section{The rank-two ellipsoid map}\label{sec:ellipsoid-map}
	
	By Proposition~\ref{prop:general-body-cone},
	$
	\mathcal M_{k,2}
	\subseteq
	\cC_{n,k}.
	$
	Moreover, every ellipsoid $AB^n$ with $A\in\operatorname{Sym}_+(n)$ is full-dimensional.
	Consequently, to prove Theorem~\ref{thm:rank-two-image}, it remains to show
	that every tensor in $\cC_{n,k}$ is attained by a centered ellipsoid.
	Theorem~\ref{thm:rank-two-main} proves the stronger statement that the
	ellipsoid map
	\begin{equation*}
		F_{k,2}:\Sym_+(n)\longrightarrow\mathbb{T}_+^2(\R^n),
		\qquad
		F_{k,2}(A)=\Phi_k^{0,2}(AB^n),
	\end{equation*}
	is a homeomorphism onto $\cC_{n,k}$. 
	
	To simplify the notation, we let
	\begin{equation*}\label{eq:D-def}
		D(a)
		=
		\operatorname{diag}(a_1,\ldots,a_n), \qquad a=(a_1,\ldots,a_n)\in\R^n. 
	\end{equation*}
	Thus $D(a)\in\Sym(n)$, and $D(a)\in\Sym_+(n)$ whenever $a_i>0$ for all $i$. Then, every $A\in\Sym_+(n)$ admits an orthogonal diagonalization
	\begin{equation}\label{eq:spectral}
		A
		=
		UD(\lambda)U^{\trans},
		\qquad
		U\in O(n),
	\end{equation}
	where $\lambda=(\lambda_1, \ldots, \lambda_n)$ is the collection of eigenvalues of $A$. As we primarily are interested in positive definite matrices, we define the \emph{exponential vector} $
	e^x=(e^{x_1},\ldots,e^{x_n})$ for $ x=(x_1, \ldots, x_n) \in \mathbb{R}^n$.
	By \eqref{eq:spectral}, for every $A \in \Sym_+(n)$ there exist $x \in \mathbb{R}^n$ and $U \in O(n)$ such that $A= 	UD(e^x)U^{\trans}$.
	Using \eqref{eq:Phi-rotation} with $s=2$, which we will refer to as \emph{rotational covariance}, we get 
	\begin{equation}\label{eq:RotationalInvariant}
		M_k(AB^n)^\sharp
		=
		U M_k(D(e^x )B^n)^\sharp U^{\trans}.
	\end{equation}
	Thus, once the map $x \mapsto M_k (D(e^x) B^n)$ has been understood,
	the orientation can be recovered via rotational arguments. This is the same spectral reduction as in
	\cite{DareKiderlen2026}, and we therefore begin with diagonal ellipsoids.
	To simplify notation define
	\begin{equation*}\label{eq:Ex-def}
		E_x
		=
		D(e^x)B^n, \quad x \in \mathbb{R}^n.
	\end{equation*}
	By the arguments from \cite[p.~5]{DareKiderlen2026} $M_k(E_x)^\sharp$ is a diagonal matrix. Hence,
	\begin{equation*}
		M_k(E_x)
		=
		\sum_{i=1}^n m_i(x)e_i^{2},
		\qquad
		m_i(x)
		=
		M_k(E_x)(e_i,e_i).
	\end{equation*}
	To make the dependence on $x$ explicit, we let $s(x)=s_k(E_x)$ be the total mass of the $k$th area measure of $E_x$. By \eqref{eq:sk-mixed-volume} and \eqref{eq:Mks-def}, it follows that 
	\begin{equation}
		s(x)=S_k(E_x,S^{n-1})=	\tr\bigl(M_k(E_x)^\sharp\bigr)= \sum_{i=1}^n 	m_i(x). \label{eq:Recall_s(x)}
	\end{equation}
	We remark, since $M_k$ is homogeneous of degree $k$, that 
	\begin{align}
		m_i(x+c\mathbf 1)
		=
		e^{kc}m_i(x), \qquad
		s(x+c\mathbf 1)=
		e^{kc}s(x), \label{eq:ScaleInvarint}
	\end{align}
	with $\mathbf 1=(1,\ldots,1)$.  Hence the vector of ratios
	$(m_1(x)/s(x), \ldots, m_n(x)/s(x))$ is scale-invariant and depends only
	on the axis ratios of $E_x$.
	We can therefore recover these ratios if we show that the map
	\begin{equation}\label{eq:Pi-def}
		\Pi:H\longrightarrow\R^n,
		\qquad
		\Pi(x)
		=
		\Bigl(\frac{m_1(x)}{s(x)},\ldots,\frac{m_n(x)}{s(x)}\Bigr)
	\end{equation}
	is a homeomorphism from the set 
	\begin{equation*}
		H
		=
		\left\{
		x\in\R^n:
		\sum_{i=1}^n x_i=0
		\right\}
	\end{equation*} onto its image. This idea of recovering axis ratios is also used in previous related works \cite{DareKiderlen2026,EriksenKiderlen2023DCG,EriksenKiderlen2023AiG}, and in the present paper the homeomorphism statement is contained in Corollary~\ref{cor:Pi-homeomorphism}. To derive this result it is convenient to define 
	\begin{equation*}
		\psi(x) = \log (s(x)).
	\end{equation*}
	The following corollary is an application of Lemma \ref{lem:linear-first-variation}.
	
	\begin{corollary}\label{cor:coordinate-derivative}
		Let $s(x)$ be given as in \eqref{eq:Recall_s(x)}. For $i=1,\ldots,n$,
		\begin{equation*}\label{eq:partial-s}
			\partial_i s(x) 
			=
			s(x)-(n-k)m_i(x).
		\end{equation*}
		Consequently, if $p_i(x)=m_i(x)/s(x)$, then
		\begin{equation}\label{eq:p-gradient-relation}
			p_i(x)
			=
			\frac{1-\partial_i\psi(x)}{n-k}.
		\end{equation}
	\end{corollary}
	
	\begin{proof}
		Let
		\begin{equation*}
			P_{e_i}=e_ie_i^{\trans}
		\end{equation*}
		be the orthogonal projection onto $\myspan{e_i} $. By the definition of the
		partial derivative,
		\begin{equation}\label{eq:NotationChange}
			\partial_i s(x) 
			=
			\left.\frac{d}{dt}\right|_{t=0}s(x+te_i).
		\end{equation}
		If we define $
		C_t
		=
		I+(e^t-1)P_{e_i}$
		then $C_t D(e^x ) =D(e^{x+t e_i})$ and thus $E_{x+t e_i}= C_t E_x$. With this notation \eqref{eq:NotationChange} becomes
		\begin{equation*}
			\partial_i s(x) 
			=
			\left.\frac{d}{dt}\right|_{t=0} s_k(C_t E_x).
		\end{equation*}
		Since $C_0=I$ and $\left.\frac{d}{dt}\right|_{t=0}
		C_t
		=P_{e_i}$
		Lemma~\ref{lem:linear-first-variation} applied with $H=P_{e_i}$ yields
		\begin{align*}
			\partial_i s(x) 
			&=
			\tr(P_{e_i})s_k(E_x)
			-
			(n-k)\,\tr\!\bigl(P_{e_i}M_k(E_x)^\sharp\bigr)\\
			&=
			s(x)-(n-k)m_i(x).
		\end{align*}
		This shows the first claim. As $\partial_i\psi(x) =\partial_i s(x)  / s(x)$ the second claim \eqref{eq:p-gradient-relation} follows directly. 
	\end{proof}
	From this corollary, we conclude that the mapping $\Pi$ given in \eqref{eq:Pi-def} satisfies
	\begin{equation}\label{eq:Pi-gradient-relation}
		\Pi(x)
		=
		\frac{1}{n-k}\bigl(\mathbf 1-\nabla\psi(x)\bigr).
	\end{equation}
	We will therefore determine the image and injectivity of $\nabla\psi$ restricted to $H$. To do this, we need another integral representation of $s(x)$ than the one used in Proposition \ref{prop:general-body-cone}. To formulate this new representation, we introduce \emph{Pl\"ucker coordinates} using linear algebra, see \cite[Chap.~10]{ShafarevichRemizov2013}, and in particular \cite[p.~350--351]{ShafarevichRemizov2013}. For the current setting, it is enough to note that the coordinates simply correspond to the maximal minors of a suitable matrix. 
	For $L\in G(n,k)$, choose an orthonormal basis
	$u_1,\ldots,u_k$ and let
	\begin{equation*}
		U_L=(u_1,\ldots,u_k)\in\R^{n\times k}.
	\end{equation*}
	Thus
	\begin{equation*}
		U_L^{\trans}U_L=I_k,
		\qquad
		P_L=U_LU_L^{\trans}.
	\end{equation*}
	For $I\subset\{1,\ldots,n\}$ with $\abs{I}=k$, let $U_L[I,:]$ denote
	the $k\times k$ submatrix consisting of the rows indexed by $I$. We  define
	the corresponding Pl\"ucker coordinate by
	\begin{equation*}
		p_I(U_L)
		=
		\det\bigl(U_L[I,:]\bigr),
	\end{equation*}
	see \cite[p.~350]{ShafarevichRemizov2013}.
	If the orthonormal basis of $L$ is changed, then $U_L$ is replaced by
	$U_LR$ for some $R\in O(k)$, so
	\begin{equation*}
		p_I(U_LR)
		=
		\det(R)p_I(U_L).
	\end{equation*}
	Hence $p_I(U_L)^2$ depends only on $L$, and we write it as $p_I(L)^2$.
	By the Cauchy--Binet formula (\cite[eq.~(3.14)]{Tao2012}), 
	\begin{equation*}
		\sum_{\abs{I}=k}p_I(L)^2
		=
		\det(U_L^{\trans}U_L)
		=
		1.
	\end{equation*}
	For $x\in\R^n$, we also use the notation $x_I=
	\sum_{i\in I}x_i.
	$
	We have now introduced enough notation regarding Pl\"ucker coordinates to state the following lemma. Before stating this lemma, we remark that Pl\"ucker coordinates relate to projective geometry through \emph{exterior product}, see \cite[p.~360]{ShafarevichRemizov2013}. In this view, the Pl\"ucker coordinates arise as the inner product between a decomposable unit $k$-vector representing $L$ and the standard basis element of $k$-th exterior power of $\R^n$.

	The lemma below does not need these concepts as it is  essentially a version of Kubota's formula, where we use the Cauchy--Binet formula and Pl\"ucker coordinates to rewrite the integrand.

	\begin{lemma}
		\label{lem:kubota-pluecker}
		Let $s(x)$ be given as in \eqref{eq:Recall_s(x)}. There is a constant $c_{n,k}>0$ such that
		\begin{equation*}\label{eq:kubota-pluecker}
			s(x)
			=
			c_{n,k}\int_{G(n,k)}
			\left(
			\sum_{\abs{I}=k}p_I(L)^2e^{2x_I}
			\right)^{1/2}
			\nu_k(dL).
		\end{equation*}
	\end{lemma}
	
	\begin{proof}
		Applying Kubota's formula as in Proposition \ref{prop:general-body-cone}, we get 
		\begin{equation}\label{eq:HelpKubota}
			s(x)
			=
			b_{n,k}
			\int_{G(n,k)}
			V_k(P_LE_x)\,\nu_k(dL)
		\end{equation}
		for some $b_{n,k}>0$. To complete the proof, we need to compute $V_k(P_LE_x)$ for a fixed $L \in G(n,k)$. 
		\\
		As $P_L E_x \subset L$, its support function satisfies 
		\begin{equation*}
			h_{P_L E_x } (u)
			=
			h_{D(e^x) B^n}(u) , \quad u \in S^{n-1} \cap L.
		\end{equation*} 
		Writing $u=U_L\tilde u\in L$ with $\tilde u\in S^{k-1}$, we obtain
		\begin{align*}
			h_{P_LE_x}(u)
			&=
			\bigl(u^\trans D(e^{2x})u\bigr)^{1/2}=
			\bigl(
			\tilde u^\trans
			U_L^\trans D(e^{2x})U_L
			\tilde u
			\bigr)^{1/2}
		\end{align*}
		using \cite[eq.~(3.5)]{DareKiderlen2026}. 
		If we define \begin{equation*}
			C_L
			=
			\bigl(U_L^\trans D(e^{2x})U_L\bigr)^{1/2},
		\end{equation*}
		then
		\begin{equation*}
			h_{P_LE_x}(U_L\tilde u)
			=
			\|C_L\tilde u\|
			=
			h_{C_LB^k}(\tilde u).
		\end{equation*}
		We therefore conclude that
		\begin{equation*}
			V_k(P_LE_x)
			=
			V_k(C_LB^k)
			=
			\kappa_k\det(C_L)
			=
			\kappa_k
			\det\bigl(U_L^\trans D(e^{2x})U_L\bigr)^{1/2},
		\end{equation*}
		using the transformation theorem in the second equality. The Cauchy--Binet formula now gives
		\begin{align*}
			\det\bigl(U_L^{\trans}D(e^{2x})U_L\bigr)
			&=
			\sum_{\abs{I}=k}
			\det\bigl((D(e^x)U_L)[I,:]\bigr)^2\\
			&=
			\sum_{\abs{I}=k}
			e^{2x_I}\det\bigl(U_L[I,:]\bigr)^2\\
			&=
			\sum_{\abs{I}=k}p_I(L)^2e^{2x_I}.
		\end{align*}
		Substitution into \eqref{eq:HelpKubota} completes the proof with $c_{n,k}=b_{n,k} \kappa_k$.
	\end{proof}

	The representation in Lemma~\ref{lem:kubota-pluecker} allows us to study
	$\psi$ using convexity. Before doing so, we note two consequences of
	\eqref{eq:ScaleInvarint}, namely
	\begin{equation*}
		\psi(x+c\mathbf 1)=\psi(x)+kc,
	\end{equation*}
	and therefore
	\begin{equation}\label{eq:psi-gradient-sum}
		\nabla\psi(x+c\mathbf 1)=\nabla\psi(x),
		\qquad
		\sum_{i=1}^n\partial_i\psi(x)=k.
	\end{equation}
	Thus the gradient contains no information about the common scale, which motivates restricting the gradient map to $H$. Define
	\begin{equation*}
		\Delta(k,n)^\circ
		=
		\left\{
		q\in\R^n:
		0<q_i<1,\quad
		\sum_{i=1}^nq_i=k
		\right\},
	\end{equation*}
	the relative interior of the hypersimplex. We can now establish the main
	property of $\psi$. 
	
	\begin{proposition}
		\label{prop:gradient-homeomorphism}
		The map
		\begin{equation*}
			\nabla\psi:H\longrightarrow\Delta(k,n)^\circ
		\end{equation*}
		is a homeomorphism. Moreover, $D^2\psi(x)[a,a]>0$ 
		for every $x\in H$ and every $a\in H\setminus\{0\}$.
	\end{proposition}
	
	\begin{proof}
		For $I\subset\{1,\ldots,n\}$ with $\abs{I}=k$, let
		$
		\mathbf 1_I=\sum_{i\in I}e_i.
		$
		For fixed $L\in G(n,k)$, define
		\begin{equation*}
			g_L(x)
			=
			\frac12
			\log\left(
			\sum_{\abs{I}=k}p_I(L)^2e^{2x_I}
			\right).
		\end{equation*}
		For almost all $L\in G(n,k)$, all Pl\"ucker coordinates 
		$p_I(L)$ are non-zero. For such $L$,
		\begin{equation}\label{eq:grad-gL}
			\nabla g_L(x)
			=
			\sum_{\abs{I}=k}w_I(L,x)\mathbf 1_I,
			\qquad
			w_I(L,x)
			=
			\frac{p_I(L)^2e^{2x_I}}
			{\sum_{\abs{J}=k}p_J(L)^2e^{2x_J}},
		\end{equation}
		where the weights are strictly positive and sum to one. 
		Hence $\nabla g_L(x)\in\Delta(k,n)^\circ$ for almost 
		all $L$. By Lemma~\ref{lem:kubota-pluecker},
		\begin{equation*}
			s(x)
			=
			c_{n,k}\int_{G(n,k)}e^{g_L(x)}\,\nu_k(dL).
		\end{equation*}
		Differentiating under the integral and defining
		\begin{equation*}
			\mu_x(dL)
			=
			\frac{e^{g_L(x)}\,\nu_k(dL)}
			{\int_{G(n,k)}e^{g_{L'}(x)}\,\nu_k(dL')},
		\end{equation*}
		we obtain
		\begin{equation}\label{eq:grad-psi-mixture}
			\nabla\psi(x)
			=
			\int_{G(n,k)}\nabla g_L(x)\,\mu_x(dL).
		\end{equation}
		It follows from \eqref{eq:grad-gL} that
		$0<\partial_i\psi(x)<1$, while 
		\eqref{eq:psi-gradient-sum} gives
		$\sum_i\partial_i\psi(x)=k$, and we conclude that 
		$\nabla\psi(x)\in\Delta(k,n)^\circ$.
		
		We now use convexity arguments to show that $\nabla\psi$ is injective when 
		restricted to $H$. Fix 
		$x\in H$, $a\in H\setminus\{0\}$ and $L\in G(n,k)$. 
		If
		\begin{equation*}
			Z(t)
			=
			\sum_{\abs{I}=k}
			p_I(L)^2e^{2x_I}e^{2ta_I},
		\end{equation*}
		then along the line $x+ta$, we have
		\begin{equation*}
			g_L(x+ta)=\frac12\log Z(t).
		\end{equation*}
		Hence
		\begin{align*}
			D^2g_L(x)[a,a]
			&=
			\left.\frac{d^2}{dt^2}\right|_{t=0}g_L(x+ta)
			=
			\frac12
			\left(
			\frac{Z''(0)}{Z(0)}
			-
			\frac{Z'(0)^2}{Z(0)^2}
			\right)\\
			&=
			2\left(
			\sum_{\abs{I}=k}w_I(L,x)a_I^2
			-
			\left(
			\sum_{\abs{I}=k}w_I(L,x)a_I
			\right)^2
			\right)
			\geq0,
		\end{align*}
		where Jensen's inequality gives the last inequality.
		Moreover, when all $p_I(L)\neq0$, equality holds if 
		and only if $a_I$ is constant over all $k$-sets $I$. 
		For any distinct indices $i,j$, choose a $(k-1)$-set 
		$J$ containing neither $i$ nor $j$. Then
		\begin{equation*}
			a_i-a_j
			=
			a_{J\cup\{i\}}-a_{J\cup\{j\}}=0.
		\end{equation*}
		Thus $a_1=\cdots=a_n$, which, since $a\in H$, implies
		that $a=0$. Consequently,
		\begin{equation}\label{eq:D2Gl}
			D^2g_L(x)[a,a]>0,
			\qquad a\in H\setminus\{0\},
		\end{equation}
		for almost all $L\in G(n,k)$.
		
		Differentiating $\psi(x)=\log s(x)$ twice in the 
		direction $a$, we obtain
		\begin{align*}
			D^2\psi(x)[a,a]
			&=
			\frac{D^2s(x)[a,a]}{s(x)}
			-
			\left(\frac{D_as(x)}{s(x)}\right)^2\\
			&=
			\int_{G(n,k)}D^2g_L(x)[a,a]\,\mu_x(dL)\\
			&\qquad+
			\int_{G(n,k)}
			\bigl(D_ag_L(x)\bigr)^2\,\mu_x(dL)
			-
			\left(
			\int_{G(n,k)}D_ag_L(x)\,\mu_x(dL)
			\right)^2\\
			&\geq
			\int_{G(n,k)}D^2g_L(x)[a,a]\,\mu_x(dL)
			>0,
		\end{align*}
		where the first inequality follows from Jensen's 
		inequality and the second from \eqref{eq:D2Gl}.
		In particular, $\psi$ is strictly convex on $H$, 
		and we conclude that $\nabla\psi$ is injective on $H$.
		
		It remains to prove surjectivity of $\nabla\psi$. 
		Fix $q\in\Delta(k,n)^\circ$. For $a\in H$, define
		$
		M(a)=\max_{\abs{I}=k}a_I.
		$
		Since
		\begin{equation*}
			\Delta(k,n)
			=
			\operatorname{conv}
			\{\mathbf 1_I:\abs{I}=k\},
		\end{equation*}
		we have
		$
		M(a)=\max_{z\in\Delta(k,n)}\ip{z}{a}.
		$
		Since $q$ belongs to the relative interior of 
		$\Delta(k,n)$, there exists $\eta_q>0$ such that
		\begin{equation*}
			q+\eta_q\frac{a}{\norm{a}}
			\in\Delta(k,n),
			\qquad a\in H\setminus\{0\}.
		\end{equation*}
		Consequently, for $a\in H\setminus\{0\}$,
		\begin{equation*}
			M(a)
			\geq
			\ip{q+\eta_q\frac{a}{\norm{a}}}{a}
			=
			\ip{q}{a}+\eta_q\norm{a},
		\end{equation*}
		and hence
		\begin{equation}\label{eq:uniform-recession}
			M(a)-\ip{q}{a}
			\geq\eta_q\norm{a},
			\qquad a\in H.
		\end{equation}
		
		We now consider
		\begin{equation}\label{eq:convex-dual-objective}
			f_q(x)=\psi(x)-\ip{q}{x},
			\qquad x\in H,
		\end{equation}
		and claim that this function attains a minimum at 
		a unique point. To show that $f_q$ attains a minimum, 
		we derive a uniform lower bound for $s(x)$. For each 
		$x\in H$, choose a $k$-set $I_x$ such that 
		$x_{I_x}=M(x)$. By Lemma~\ref{lem:kubota-pluecker},
		\begin{equation*}
			s(x)
			\geq
			c_{n,k}e^{M(x)}
			\int_{G(n,k)}
			\abs{p_{I_x}(L)}\,\nu_k(dL).
		\end{equation*}
		There are only finitely many $k$-sets, and each 
		integral is strictly positive. Hence
		\begin{equation*}
			\beta
			=
			c_{n,k}
			\min_{\abs{I}=k}
			\int_{G(n,k)}
			\abs{p_I(L)}\,\nu_k(dL)
			>0
		\end{equation*}
		is independent of $x$, and
		$
		s(x)\geq\beta e^{M(x)}.
		$
		Now, using \eqref{eq:uniform-recession} and 
		\eqref{eq:convex-dual-objective}, we get
		\begin{equation*}
			f_q(x)
			\geq
			\log\beta+\eta_q\norm{x}.
		\end{equation*}
		Since $f_q$ is continuous and 
		$f_q(x)\rightarrow\infty$ for $\norm{x}\rightarrow\infty$,
		there exists some $x_q\in H$ where $f_q$ attains 
		its global minimum. Moreover, as $\psi$ is strictly 
		convex on $H$, the minimizing point $x_q$ is unique. 
		We claim that
		\begin{equation}\label{eq:xq=q}
			\nabla\psi(x_q)=q.
		\end{equation}
		Indeed, the directional derivative of $f_q$ vanishes 
		at $x_q$, and we get
		\begin{equation}\label{eq:first-order-q}
			0
			=
			\ip{\nabla\psi(x_q)-q}{a},
			\qquad a\in H.
		\end{equation}
		By \eqref{eq:psi-gradient-sum}, we have
		$\nabla\psi(x_q)-q\in H$. Thus, choosing 
		$a=\nabla\psi(x_q)-q$ in \eqref{eq:first-order-q} 
		gives
		\begin{equation*}
			0=\norm{\nabla\psi(x_q)-q}^2,
		\end{equation*}
		which proves \eqref{eq:xq=q}. Since 
		$q\in\Delta(k,n)^\circ$ was arbitrary, the map 
		$\nabla\psi$ is surjective. Overall, we conclude 
		that $\nabla\psi$ is a bijection.
		
		It remains to prove continuity of the inverse. 
		Since the Hessian of $\psi|_H$ is positive definite, 
		the derivative of $\nabla\psi|_H$ is invertible as 
		a linear map from $H$ to $H$. Thus, continuity of 
		the inverse follows from the inverse function theorem.
	\end{proof}
	
	We now return to the normalized eigenvalue map $\Pi$ given in \eqref{eq:Pi-def}. Applying Proposition~\ref{prop:gradient-homeomorphism} and using \eqref{eq:Pi-gradient-relation} directly give the following corollary.

	\begin{corollary}\label{cor:Pi-homeomorphism}
		The map $\Pi$ is a homeomorphism from $H$ onto
		\begin{equation*}\label{eq:Pnk-def}
			\mathcal P_{n,k}
			=
			\left\{
			p=(p_1, \ldots, p_n)\in\R^n:
			p_i>0,\quad
			\sum_{i=1}^np_i=1,\quad
			p_i<\frac1{n-k}
			\right\}.
		\end{equation*}
	\end{corollary}
	Corollary~\ref{cor:Pi-homeomorphism} contains the essential part used in the proof of Theorem~\ref{thm:rank-two-main}. 
	The normalized eigenvalues given by the map $\Pi$  uniquely determine the
	axis ratios of a diagonal ellipsoid. It remains only to recover the common
	scale and then use the spectral decomposition to recover the orientation.
	We can therefore complete the proof of
	Theorem~\ref{thm:rank-two-main}. 
	\begin{proof}[Proof of Theorem~\ref{thm:rank-two-main}]
		
		Since $\Phi_k^{0,2}$ is a fixed positive multiple of $M_k$ and
		$\cC_{n,k}$ is invariant under multiplication by positive constants, it is
		enough to prove the corresponding result for
		\begin{equation*}
			\widetilde F_{k,2}(A)
			=
			M_k(AB^n), \quad A \in \Sym_+(n).
		\end{equation*}
		By Proposition~\ref{prop:general-body-cone}, its image is contained in
		$\cC_{n,k}$. We first prove surjectivity.
		
		Let $T\in\cC_{n,k}$ and diagonalize its associated matrix as
		\begin{equation*}
			T^\sharp
			=
			UD(\lambda)U^{\trans},
			\qquad
			\lambda=(\lambda_1,\ldots,\lambda_n),
			\qquad U\in O(n).
		\end{equation*}
		Put
		\begin{equation*}
			\tau
			=
			\tr(T^\sharp)
			=
			\sum_{i=1}^n\lambda_i,
			\qquad
			p_i
			=
			\frac{\lambda_i}{\tau}.
		\end{equation*}
		Since $T\in\cC_{n,k}$, the vector
		$p=(p_1,\ldots,p_n)$ belongs to $\mathcal P_{n,k}$. By
		Corollary~\ref{cor:Pi-homeomorphism}, there is a unique $x\in H$ such that
		\begin{equation*}
			\Pi(x)=p.
		\end{equation*}
		The vector $x$ determines the axis ratios, but not the common scale. By
		\eqref{eq:ScaleInvarint}, we can find a unique $c\in\R$ satisfying
		\begin{equation}\label{eq:scale-c}
			s(x+c \1 )=e^{kc}s(x)=\tau.
		\end{equation}
		Define
		\begin{equation*}\label{eq:A-inverse-formula}
			A
			=
			UD(e^{x+c\mathbf 1})U^{\trans}.
		\end{equation*}
		The eigenvalues of $M_k(E_x)^\sharp$ are $m_i(x)=s(x)p_i$. Therefore,
		using homogeneity,
		\begin{align*}
			M_k\bigl(D(e^{x+c\mathbf 1})B^n\bigr)^\sharp
			&=
			e^{kc}M_k(E_x)^\sharp\\
			&=
			D\bigl(e^{kc}s(x)p_1,\ldots,e^{kc}s(x)p_n\bigr)\\
			&=
			D(\lambda).
		\end{align*}
		Rotational covariance now gives
		\begin{align*}
			M_k(AB^n)^\sharp
			&=
			U
			M_k\bigl(D(e^{x+c\mathbf 1})B^n\bigr)^\sharp
			U^{\trans}\\
			&=
			UD(\lambda)U^{\trans}\\
			&=
			T^\sharp.
		\end{align*}
		Thus $M_k(AB^n)=T$, proving surjectivity onto $\cC_{n,k}$.

		Injectivity of
		$\widetilde F_{k,2}$ follows from the bijectivity of $\Pi$ together with
		\eqref{eq:scale-c} (see \cite{DareKiderlen2026} for more detailed arguments). Thus $\widetilde F_{k,2}$ is a bijection from $\Sym_+(n)$ onto $\cC_{n,k}$. Furthermore, the map is continuous, which can be seen using weak continuity of area measures. To show that the inverse mapping is continuous, we note that both $\Sym_+(n)$ and $\cC_{n,k}$ are
		open subsets of real vector spaces of dimension
		$
		n(n+1)/2.
		$
		Thus, Brouwer's invariance-of-domain theorem
		\cite[Sec.~2.B]{Hatcher2002} implies that $\widetilde F_{k,2}$ is a homeomorphism onto its image. As the map is surjective onto
		$\cC_{n,k}$, its inverse is continuous, and hence
		$\widetilde F_{k,2}$ is a homeomorphism. This ends the proof.
	\end{proof}
	With the proof of Theorem~\ref{thm:rank-two-main} done, we reiterate that together with
	Proposition~\ref{prop:general-body-cone}, the proof of Theorem~\ref{thm:rank-two-image} is immediate. Indeed,
	\begin{equation*}
		\mathcal E_{k,2}
		=
		\cC_{n,k}
		\subseteq
		\mathcal M_{k,2}
		\subseteq
		\cC_{n,k},
	\end{equation*}
	and therefore
	\begin{equation*}
		\mathcal M_{k,2}
		=
		\mathcal E_{k,2}
		=
		\cC_{n,k}.
	\end{equation*}

	Thus every rank-two tensor arising from a full-dimensional convex body is
	realized by a unique centered ellipsoid as described in Corollary \ref{cor:associated-ellipsoid}. If $k=n-1$, then $n-k=1$ and the inequalities defining
	$\cC_{n,k}$ are automatic for every positive definite tensor, so
	$
	\cC_{n,n-1}
	=
	\mathbb{T}_{+}^2(\R^n).
	$
	For $n=2$ and $k=1$, Theorem~\ref{thm:rank-two-main} reduces to the planar
	ellipse reconstruction theorem. For $n=3$ and $k=1$, membership in
	$\cC_{3,1}$ means that the three eigenvalues satisfy the strict triangle
	inequalities.
	
	The proof is also constructive. Given $T\in\cC_{n,k}$, one first
	diagonalizes $T^\sharp$ and normalizes its eigenvalues. The corresponding
	axis ratios are recovered through the inverse of $\Pi$, or equivalently from
	the unique minimizer of
	$
	x\longmapsto\psi(x)-\ip{q}{x},
	\qquad x\in H,
	$ where
	$	q_i
	=
	1-(n-k) \lambda_i(T) / \tr(T^\sharp)$.
	The common scale is then obtained from \eqref{eq:scale-c}, while the
	eigenspaces of $T^\sharp$ determine the orientation. Thus the inverse problem
	reduces to a spectral decomposition followed by a convex
	optimization problem on $H$.

	\section{Final remarks}\label{sec:higher-rank}
	
	The results so far concern translation-invariant Minkowski tensors of rank two.
	We now briefly consider higher ranks, $\Phi_k^{0,s}$ with $s>2$. Two questions
	arise naturally: does such a tensor still determine a centered ellipsoid
	uniquely, and how large is the image of the corresponding ellipsoid map?
	The answers are different for odd and even ranks.
	
	The relation between different translation-invariant Minkowski tensors can partly be described by a trace relation. For
	$T\in\mathbb{T}^s(\R^n)$, $s\geq2$, define
	\begin{equation*}
		\tr_s(T)(x_1,\ldots,x_{s-2})
		=
		\sum_{i=1}^n
		T(e_i,e_i,x_1,\ldots,x_{s-2}).
	\end{equation*}
	In particular,
	\begin{equation*}
		\tr_s(u^{ s})
		=
		u^{s-2},
		\qquad u\in S^{n-1}.
	\end{equation*}
	For translation-invariant Minkowski tensors, we then have
	\begin{equation*}
		\Phi_k^{0,s-2}(K)
		=
		\frac{2\pi s(s-1)}{n-k+s-2}\,
		\tr_s\Phi_k^{0,s}(K).
	\end{equation*}
	This follows from \eqref{eq:Phi-M-relation} and
	$\omega_{j+2}=2\pi\omega_j/j$.
	For the surface-tensor case, see also
	\cite[Remark~3.1]{KousholtKiderlen2016}.
	
	For $m\geq2$, it follows by repeated contraction that the linear map
	\begin{equation*}
		L_{k,2m}
		=
		\left[
		\prod_{\ell=2}^{m}
		\frac{2\pi(2\ell)(2\ell-1)}
		{n-k+2\ell-2}
		\right]
		\tr_4\circ\tr_6\circ\cdots\circ\tr_{2m}
	\end{equation*}
	satisfies
	\begin{equation}\label{eq:L-even-Phi2}
		L_{k,2m}\Phi_k^{0,2m}(K)
		=
		\Phi_k^{0,2}(K).
	\end{equation}
	Thus $\Phi_k^{0,\widetilde s}(K)$ can be recovered from $\Phi_k^{0,s}(K)$ whenever $0\leq\widetilde s\leq s$ and $\widetilde s$ and $s$ have the same parity. For $s\geq1$, we can define
	\begin{equation*}
		F_{k,s}:\Sym_+(n)\longrightarrow\mathbb{T}^s(\R^n),
		\qquad
		F_{k,s}(A)=\Phi_k^{0,s}(AB^n),
	\end{equation*}
	and let
	\begin{equation*}
		\cE_{k,s}=F_{k,s}\bigl(\Sym_+(n)\bigr)
	\end{equation*}
	denote its image. The rank-two result immediately gives the following
	description of the reconstruction problem in higher ranks.

	For odd $s$, this image is trivial as every centered ellipsoid has even area measures. As $u\mapsto u^{ s}$ is odd, 
	\begin{equation*}
		\Phi_k^{0,s}(AB^n)=0
	\end{equation*}
	for every $A\in\Sym_+(n)$, and therefore $\cE_{k,s}=\{0\}$ for all odd $s$.
	
	The situation is different for even ranks. Let $s=2m$ with $m \geq 2$. Applying
	\eqref{eq:L-even-Phi2} to an ellipsoid gives
	\begin{equation*}
		L_{k,2m}F_{k,2m}(A)=F_{k,2}(A).
	\end{equation*}

	Since $F_{k,2}$ is injective by Theorem~\ref{thm:rank-two-main},
	the identity $L_{k,2m}F_{k,2m}=F_{k,2}$ implies that $F_{k,2m}$
	is injective. Moreover, $F_{k,2m}$ is continuous by weak continuity
	of area measures, and its inverse on $\cE_{k,2m}$ is given by
	\begin{equation*}
		F_{k,2m}^{-1}(T)
		=
		F_{k,2}^{-1}\bigl(L_{k,2m}T\bigr),
		\qquad T\in\cE_{k,2m}.
	\end{equation*}
	This inverse is continuous because $L_{k,2m}$ is linear and
	$F_{k,2}^{-1}$ is continuous. Consequently,
	\begin{equation*}
		F_{k,2m}:\Sym_+(n)\longrightarrow\cE_{k,2m}
	\end{equation*}
	is a homeomorphism. Thus, for every even rank $s>2$, the ellipsoid
	image $\cE_{k,s}$ is homeomorphic to $\Sym_+(n)$.
	
	However, $\cE_{k,2m}$ has empty interior in
	$\mathbb T^{2m}(\mathbb R^n)$. To see this, first note that the
	restriction of $L_{k,2m}$ to $\cE_{k,2m}$ is injective. This can be seen by using \eqref{eq:L-even-Phi2}  and Theorem~\ref{thm:rank-two-main}.
	On the other hand, for $m\geq2$,
	\begin{align*}
		\dim\mathbb T^{2m}(\mathbb R^n)
		&=\binom{n+2m-1}{2m}
		>\frac{n(n+1)}2
		=\dim\mathbb T_+^2(\mathbb R^n),
	\end{align*}
	using \eqref{eq:dimtrace}. 
	Hence $\ker L_{k,2m}$ contains a non-zero tensor $W$.
	If $\cE_{k,2m}$ contained an open ball, that ball would contain
	two distinct tensors $T$ and $T+\varepsilon W$ for sufficiently
	small $\varepsilon>0$. Their images under $L_{k,2m}$ would agree,
	contradicting injectivity on $\cE_{k,2m}$.
	
	These observations distinguish uniqueness from existence in the
	higher-rank association problem. If a centered ellipsoid has the
	same translation-invariant Minkowski tensor of even rank $2m$
	as a full-dimensional convex body $K$, then contraction shows
	that it must be the associated ellipsoid determined by
	$\Phi_k^{0,2}(K)$. Thus a matching centered ellipsoid is unique
	whenever it exists. Neither this argument nor the empty-interior
	statement establishes whether every $\Phi_k^{0,2m}(K)$ belongs
	to $\cE_{k,2m}$.
	
	For higher ranks, two questions remain. What is the image of
	\begin{equation*}
		K\longmapsto \Phi_k^{0,s}(K)
	\end{equation*}
	on full-dimensional convex bodies, and can a suitable subclass of convex bodies parametrize this image?

	This question can also be related to the Christoffel--Minkowski problem. The Christoffel--Minkowski problem asks which measures on the sphere arise as area measures $S_k(K,\cdot)$ of convex bodies, see \cite[Sec.~8]{Schneider2014}.
	
	We have that $\Phi_k^{0,s}(K)$ can be seen as proportional to the $s$th moments of the area measure $S_k(K,\cdot)$. In this view, describing the image of $\Phi_k^{0,s}$ may be viewed as a moment version of the Christoffel--Minkowski problem. A characterization of these images could therefore provide an alternative approach into understanding the Christoffel--Minkowski problem.
	
	More precisely, consider the joint images
	\begin{equation*}
		\mathcal J_{k,m}
		=
		\left\{
		\bigl(\Phi_k^{0,2m}(K),\Phi_k^{0,2m+1}(K)\bigr)
		:
		K\in\mathcal K^n,\ \operatorname{int}K\neq\varnothing
		\right\},
		\qquad m\geq0.
	\end{equation*}
	By the trace relation above, each pair determines all
	lower-rank tensors through rank $2m+1$.
	Thus, characterizing $\mathcal J_{k,m}$ amounts to describing
	which truncated moment sequences can arise from the
	$k$th area measure of a full-dimensional convex body.
	
	Since a finite measure on the sphere is determined by all
	its moments, these joint images may provide a more geometric approach to the  Christoffel--Minkowski
	problem.

	\section*{Acknowledgements}
	This work was supported by the Aarhus University Research
	Foundation under grant number AUFF-E-2025-9-20.
	
	\section*{Data availability}
	No datasets were generated or analyzed during this study.

	\section*{Declaration of AI-assisted technologies}
	ChatGPT (OpenAI) was used, under the author's guidance, to
	explore generalizations of ideas from
	\cite{EriksenKiderlen2023AiG,EriksenKiderlen2023DCG,DareKiderlen2026}
	and to assist in developing preliminary mathematical arguments
	and manuscript text.
	Through iterative guidance by the author, this process produced
	a preliminary draft in which early versions of
	Lemma~\ref{lem:linear-first-variation},
	the exterior-product interpretation underlying
	Lemma~\ref{lem:kubota-pluecker}, and
	Corollary~\ref{cor:coordinate-derivative}
	were identified as essential.
	These results were then developed into the full manuscript,
	with ChatGPT assisting in subsequent proof development and revision.
	The author carefully checked and rewrote the arguments
	and manuscript to clarify the essential steps and provide
	complete mathematical justifications. The author takes
	full responsibility for the final manuscript.

	\bibliographystyle{plain}
	\bibliography{references}
	
\end{document}